\documentclass[a4paper]{article}
\usepackage{amsmath,amssymb}
\usepackage{graphicx}
\usepackage{tabularx}
\usepackage[hidelinks]{hyperref}
\title{A Computational Study of Maximally Equidistributed Decimated GFSR Pseudorandom Number Generators}
\author{Hiroshi Haramoto\thanks{\rightskip=0pt plus 1fil\relax\hangindent=1.8em\hangafter=1 Center for Data Science, Ehime University,
3 Bunkyocho, \mbox{Matsuyama}, \mbox{Ehime 790-8577, Japan}\\
Email address: \texttt{haramoto@ehime-u.ac.jp}}
\ and Kosei Kawamura\thanks{\rightskip=0pt plus 1fil\relax\hangindent=1.8em\hangafter=1 Graduate School of Science and Engineering, Ehime University,
2-5 Bunkyocho, \mbox{Matsuyama}, \mbox{Ehime 790-8577, Japan}\\
Email address: \texttt{m807056b@mails.cc.ehime-u.ac.jp}}}
\date{}
\hypersetup{
  pdftitle={A Computational Study of Maximally Equidistributed Decimated GFSR Pseudorandom Number Generators},
  pdfauthor={Hiroshi Haramoto and Kosei Kawamura},
  pdfkeywords={decimated GFSR, pseudorandom number generator, maximal equidistribution, primitive pentanomial, lattice reduction}
}

\begin{document}
\maketitle
\begin{abstract}
We study decimated GFSR generators based on 22 primitive pentanomials at 32- and 64-bit word sizes. Using lattice reduction, we identify 83 maximally equidistributed (ME) parameter sets, including three absent from Wu's table within his search range, and verify them independently by Gaussian elimination. Only three polynomial--decimation factor pairs are ME at both word sizes for odd factors up to 99. At both word sizes, the median dimension defect drops sharply between decimation factors 1 and 11. The 32-bit ME generators are also tested using BigCrush.
\end{abstract}
{\small\noindent\textbf{Keywords:} decimated GFSR, pseudorandom number generator, maximal equidistribution, primitive pentanomial, lattice reduction\par}

\section{Introduction}
Tausworthe generators \cite{Tausworthe1965} and generalized feedback shift register (GFSR) generators \cite{LewisPayne1973} are classical pseudorandom number generators based on linear recurrences over $\mathbb{F}_2$. The dimension of equidistribution with $v$-bit accuracy is a standard criterion for evaluating successive outputs of such generators \cite{FushimiTezuka1983,CoutureLEcuyerTezuka1993}. Maximal equidistribution (ME) has been used as a parameter-selection criterion for combined Tausworthe and LFSR generators \cite{LEcuyer1996,LEcuyer1999}. Other approaches include linear output transformations \cite{Harase2009} and 64-bit ME generators with Mersenne prime periods \cite{HaraseKimoto2018}.

Wu \cite{Wu2001} studied GFSR generators based on a special class of primitive pentanomials and adopted Fushimi's initialization method \cite{Fushimi1989}.\ Wu \cite{Wu2006} subsequently searched six primitive pentanomials of degrees $p=89,127,\allowbreak 521,607,\allowbreak 1279,3217$ from Kurita and Matsumoto \cite{KuritaMatsumoto1991} for odd decimation factors $3\leq d\leq99$, reporting seven 32-bit ME parameter sets. Nishimura \cite{Nishimura2024} searched for 64-bit ME GFSR generators, including combined generators, by varying the pentanomials and using power-of-two decimation of word sequences for initialization. In contrast, we fix the tabulated primitive pentanomials and vary the odd decimation factor of the underlying binary sequence. We extend Wu's search to all 20 pentanomials in Table B of \cite{KuritaMatsumoto1991} and the two degree-86243 pentanomials in Table 2 of \cite{KumadaLeebKuritaMatsumoto2000}, for both 32- and 64-bit word sizes. We use the SIS method (Sect.~\ref{sec:sis}) for the search and Gaussian elimination to verify the ME parameter sets.

\section{Decimated GFSR and Equidistribution}
Let $p$ be a Mersenne exponent and let
\begin{equation}
 \chi(x)=x^p+x^{q_3}+x^{q_2}+x^{q_1}+1,
 \qquad p>q_3>q_2>q_1>0,
 \label{eq:poly}
\end{equation}
be primitive over $\mathbb{F}_2$. The recurrence
\begin{equation}
 a_{n+p}=a_{n+q_3}+a_{n+q_2}+a_{n+q_1}+a_n
 \label{eq:rec}
\end{equation}
over $\mathbb{F}_2$ with a nonzero initial state generates an $M$-sequence $(a_n)$ of period $T\mathrel{:=}2^p-1$ \cite{Golomb1982}.
Here $d$ is a positive integer less than $T$; put $b_n\mathrel{:=}a_{dn}$. As $T$ is prime, $(b_n)$ also has period $T$. In this study we use the equivalent Tausworthe representation \cite{Fushimi1989,Wu2006} with word size $w=32$ or 64:
\begin{equation}
 X_n^{(d,w)}\mathrel{:=}(b_{wn},b_{wn+1},\ldots,b_{wn+w-1}),
 \label{eq:output}
\end{equation}
where the first coordinate is the most significant bit. The corresponding decimated GFSR representation has coordinates $a_{dn+i\tau}$, $0\leq i<w$, where $w\tau\equiv d\pmod T$. Let $\alpha$ be a root of $\chi$ and $\operatorname{Tr}\mathrel{:=}\operatorname{Tr}_{\mathbb{F}_{2^p}/\mathbb{F}_2}$ the field trace. Write $a_j=\operatorname{Tr}(\beta\alpha^j)$ with $\beta\in\mathbb{F}_{2^p}^{\times}$. Since $w$ is a power of two, $\operatorname{Tr}(z^w)=\operatorname{Tr}(z)$ gives
\[
 a_{dn+i\tau}=\operatorname{Tr}(\beta^w\alpha^{d(wn+i)}).
\]
The bijection $\beta\mapsto\beta^w$ identifies the two output sequences up to a change of initial state, so their equidistribution properties coincide \cite{Wu2006}.

The characteristic polynomial $\chi_d$ of $(b_n)$ is the minimal polynomial of $\alpha^d$. If $d'\equiv2^r d\pmod T$ for an integer $r\geq0$, then $\chi_{d'}=\chi_d$ and the two binary sequences differ at most by a phase. Hence their word-output equidistribution dimensions coincide. Every even positive factor in the search range has the same profile as its odd part.

Let $S=\mathbb{F}_2^p$ be the state space of $(b_n)$ and $f:S\to S$ the state transition defined by
\[
 f(b_n,\ldots,b_{n+p-1})\mathrel{:=}(b_{n+w},\ldots,b_{n+w+p-1}).
\]
Since $\gcd(w,T)=1$, $f$ has a single nonzero cycle of length $T$. For $1\leq v\leq w$, let $o_v:S\to\mathbb{F}_2^v$ give the $v$ most significant bits of the output in Eq.~\eqref{eq:output}. Define $k(v)$ as the largest positive integer $k$ for which the linear map $S\to(\mathbb F_2^v)^k$
\begin{equation}
 s\longmapsto(o_v(s),o_v(f(s)),\ldots,o_v(f^{k-1}(s)))
 \label{eq:map}
\end{equation}
is surjective. If no such $k$ exists, set $k(v)=0$. For $1\leq k\leq k(v)$, the map gives each $kv$-bit pattern $2^{p-kv}$ times over all states; over a full period, only the all-zero pattern occurs one fewer time. Since $S$ has dimension $p$, $k(v)\leq\lfloor p/v\rfloor$. The total dimension defect is defined by
\begin{equation}
 \Delta\mathrel{:=}\sum_{v=1}^{w}\left(\left\lfloor\frac{p}{v}\right\rfloor-k(v)\right).
 \label{eq:delta}
\end{equation}
A generator is ME if $\Delta=0$. This definition also covers $w>p$: $k(v)=0$ for $v>p$, so those accuracies add no defect. For each $0<d<T$, $k(1)=p$ because the sequence $(b_{wn})$ is also an $M$-sequence, and $k(w)=\lfloor p/w\rfloor$ because consecutive complete words consist of consecutive terms of $(b_n)$.
Wu uses the reciprocal polynomial convention, which does not affect $k(v)$, since equidistribution is invariant under reversal of the underlying binary sequence.

\section{Computational Methods}
\subsection{Direct rank computation}\label{sec:rank}
Gaussian elimination tests the surjectivity of the map in Eq.~\eqref{eq:map} \cite{FushimiTezuka1983}. Its $kv\times p$ matrix $B_{k,v}$ has row $vi+j+1$ given by the coefficients of $x^{wi+j}\bmod\chi_d(x)$ in ascending degree ($0\leq i<k$, $0\leq j<v$). For $k\geq1$,
\begin{equation}
 k(v)\geq k\quad\Longleftrightarrow\quad
 \operatorname{rank}_{\mathbb F_2}B_{k,v}=kv.
 \label{eq:rank}
\end{equation}
For $v\leq p$, we append $v$ rows at a time, retaining the echelon basis, until rank deficiency occurs or $k=\lfloor p/v\rfloor$ is reached. Processing at most $p$ rows per $v$ requires $O(p^3)$ bit operations per $v$ and $O(wp^3)$ for all $k(v)$. For ME verification, it suffices to check full row rank at $k=\lfloor p/v\rfloor$ for $1\leq v\leq\min(w,p)$.

\subsection{Polynomial lattice methods}
Even this rank test is computationally expensive for large $p$. To avoid large binary matrices, Couture, L'Ecuyer and Tezuka \cite{CoutureLEcuyerTezuka1993} used lattices over the formal power series field $K=\mathbb F_2((t^{-1}))$. For a nonzero state $s_0\in S$, put
\begin{equation}
 G_v(s_0)\mathrel{:=}\sum_{i\geq0}o_v(f^i(s_0))t^{-i-1}.
\end{equation}
Let $\Lambda_v$ be the $\mathbb F_2[t]$-lattice generated by $G_v(s_0)$ and the standard basis vectors of $K^v$. The state transition $f$ has irreducible characteristic polynomial $\chi_d$, since $\alpha^{wd}$ is a Frobenius conjugate of $\alpha^d$. The lattice characterization \cite{CoutureLEcuyerTezuka1993} gives $k(v)=-\nu_v$, where $\nu_v$ is the largest successive minimum of $\Lambda_v$ in degrees (vector degree is the maximum component degree, with $\deg 0\mathrel{:=}-\infty$). Couture and L'Ecuyer \cite{CoutureLEcuyer2000} improved the computation using the dual lattice, whose shortest nonzero vector has degree $k(v)$; reduced bases are reused in increasing order of $v$.

\subsection{SIS method}\label{sec:sis}
Harase, Matsumoto and Saito \cite{HaraseMatsumotoSaito2011} proposed SIS, combining Schmidt's generating-set reduction (SGR), inductive projection and state representation. Unlike the dual-lattice method, SIS first reduces the generating set of $\Lambda_w$, then projects the reduced basis of $\Lambda_v$ onto its first $v-1$ coordinates and applies SGR again. The fractional part (negative-degree terms) of each lattice vector is represented by a generator state. Thus the values $k(v)$ are computed in decreasing order of $v$, without forming dual lattices (with $k(v)=0$ for $v>p$). Under the assumptions of negligible transition and output costs and their average-case estimate of reduction steps, the authors obtain $O(wp^2+w^3p+w^4)$ bit operations (Theorem 4.3 in \cite{HaraseMatsumotoSaito2011}).

\section{Decimation Search and Results}
\subsection{Search procedure and verification}
We implemented SIS in C++ with NTL \cite{ShoupNTL} for polynomial arithmetic. For each pentanomial and word size, we computed all $k(v)$ over the common search range $d=1,3,\ldots,99$. If none gave ME, we searched $d=101,103,\ldots$ until the first ME decimation factor.

For $(p,w,d)=(19937,32,235)$, our SIS and direct rank computations (Sect.~\ref{sec:rank}) gave identical values of all $k(v)$. Median times were 0.12 and 172.55 seconds, respectively (five runs on a 2020 M1 MacBook Air, excluding common characteristic-polynomial computation).

We independently verified each ME candidate by Gaussian elimination using Eq.~\eqref{eq:rank}. We also computed the minimal polynomial $\chi_d(x)$ from the first $2p$ bits of $(b_n)$ using the Berlekamp--Massey algorithm \cite{LidlNiederreiter1997}.

\subsection{Search results}
\begin{table}[!t]
\caption{ME factors for Eq.~\eqref{eq:poly}: all odd ME factors $d\leq99$, or the smallest odd ME factor if none exists. $\widetilde\Delta_w$ is the median defect over the 50 odd factors $d\leq99$. Parentheses give the number of nonzero terms in $\chi_d(x)$. Labels 86243-a and 86243-b distinguish the two degree-86243 pentanomials. Underlining marks agreement with Wu \cite{Wu2006}; bold marks additional ME factors within his range or corrected term counts.}
\label{tab:results}
\centering
\small
\setlength{\tabcolsep}{3pt}
\renewcommand{\arraystretch}{1.12}
\begin{tabularx}{\textwidth}{@{}rrrrr>{\raggedright\arraybackslash}Xr>{\raggedright\arraybackslash}X@{}}
\hline
 & & & & \multicolumn{2}{c}{$w=32$} & \multicolumn{2}{c}{$w=64$}\\
$p$ & $q_3$ & $q_2$ & $q_1$ & $\widetilde\Delta_{32}$ & ME $d$ & $\widetilde\Delta_{64}$ & ME $d$\\
\hline
31 & 23 & 11 & 9 & 2.0 & 9(15), 25(11), 79(23) & 2.0 & 47(15), 59(17), 67(17), 79(23), 95(17) \\
61 & 43 & 26 & 14 & 4.0 & 657(37) & 4.0 & 77(29), 89(39) \\
89 & 69 & 40 & 20 & 3.0 & \underline{31}(\underline{29}), \underline{65}(\underline{37}) & 3.0 & 37(35), 53(47), 55(45), 79(49) \\
107 & 82 & 57 & 31 & 2.0 & 7(23), 31(45), 41(53), 61(41), 77(49), 81(57), 95(51), 99(49) & 2.0 & 5(17), 9(29), 43(51), 51(31), 59(53) \\
127 & 83 & 63 & 22 & 4.0 & \underline{7}(\underline{25}), \underline{15}(\underline{55}), \underline{53}(\textbf{51}) & 5.0 & 99(57) \\
521 & 447 & 197 & 86 & 4.0 & 131(233) & 5.5 & 1011(255) \\
607 & 461 & 307 & 167 & 2.0 & \underline{61}(\underline{249}), \textbf{65}(253), \textbf{75}(275), \textbf{83}(267) & 2.0 & 41(235), 47(255), 65(253) \\
1279 & 988 & 630 & 339 & 4.0 & \underline{81}(\underline{459}) & 4.0 & 279(567) \\
2203 & 1656 & 1197 & 585 & 3.5 & 59(753), 73(801), 87(889) & 3.0 & 63(453) \\
2281 & 1709 & 1109 & 577 & 7.0 & 323(1071) & 9.0 & 64875(1169) \\
3217 & 2381 & 1621 & 809 & 5.0 & 113(1249) & 6.0 & 1349(1587) \\
4253 & 3297 & 2254 & 1093 & 3.0 & 89(1615) & 3.0 & 47(1153), 71(1471) \\
4423 & 3299 & 2273 & 1171 & 4.0 & 149(1831) & 4.0 & 157(1861) \\
9689 & 7712 & 5463 & 2799 & 4.0 & 57(2411) & 4.0 & 111(2811) \\
9941 & 7449 & 4964 & 2475 & 5.0 & 87(975) & 5.5 & 47(453) \\
11213 & 8218 & 6181 & 2304 & 3.0 & 25(459), 71(3249), 79(3521), 91(3909), 93(3725) & 2.0 & 25(459), 49(2123), 69(3291), 77(3413) \\
19937 & 14554 & 8423 & 3820 & 6.0 & 235(8081) & 6.0 & 1355(9469) \\
21701 & 15986 & 11393 & 5073 & 6.5 & 117(6763) & 8.0 & 1837(10565) \\
23209 & 17777 & 11796 & 5005 & 5.0 & 71(5287) & 5.5 & 195(9109) \\
44497 & 35504 & 18756 & 10561 & 9.0 & 621(20057) & 10.5 & 1263(20945) \\
86243-a & 62833 & 50942 & 11754 & 7.0 & 197(28103) & 8.5 & 2251(40967) \\
86243-b & 64043 & 41667 & 19434 & 8.5 & 247(29601) & 11.0 & 209(27205) \\
\hline
\end{tabularx}
\end{table}

Table~\ref{tab:results} covers 22 pentanomials of 21 degrees ($31\leq p\leq86243$). In the common search range ($2200$ combinations), 33 and 28 parameter sets are ME at $w=32$ and 64, respectively. The extended search yielded 43 and 40, respectively; all 83 were independently verified by direct rank computation.

We reproduced all seven 32-bit ME factors in Wu's table \cite{Wu2006}, correcting the term count from 52 to 51 for $(p,d)=(127,53)$. Since an irreducible polynomial $\chi_d(x)$ of degree greater than one over $\mathbb F_2$ is not divisible by $x+1$, we have $\chi_d(1)=1$, and hence the number of its nonzero terms is odd. For $p=607$, we also found $d=65,75,83$ within his range. Of the 58 polynomial--decimation factor pairs ME at either word size for $d\leq99$, only three are ME at both: $(31,79)$, $(607,65)$ and $(11213,25)$. The smallest ME factors for 86243-a and 86243-b are 197 and 247 at $w=32$, but 2251 and 209 at $w=64$. For $p=2281$, the smallest 64-bit ME factor is 64875.

\begin{figure}[tbp]
\centering
\includegraphics[width=\textwidth]{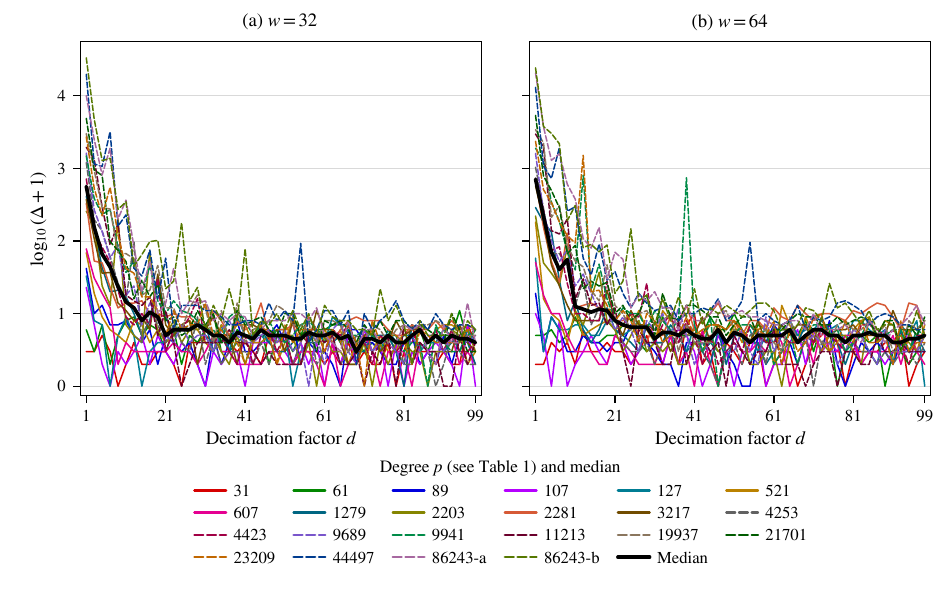}
\caption{Total dimension defects for odd $d=1,3,\ldots,99$. Colored lines represent individual primitive pentanomials (identified by degree as in Table~\ref{tab:results}); the thick black line is $\log_{10}(1+\operatorname{median}\Delta)$ over the 22 polynomials at each $d$. Lines connect adjacent sampled factors.}
\label{fig:delta}
\end{figure}

SIS computes all $k(v)$ efficiently even for large defects, allowing us to examine $\Delta$ versus $d$ in Fig.~\ref{fig:delta}. Since $\Delta$ tends to be larger for higher $p$, especially at $d=1$ (without decimation), we plot $\log_{10}(\Delta+1)$ to compare degrees and include ME generators ($\Delta=0$). For $w=32$ and 64, the median defects are 563.5 and 709 at $d=1$, 13.5 and 11.5 at $d=11$, and 4 and 7 at $d=21$, respectively. Median reductions are largest at small $d$; profiles are not monotone. For $(p,d)=(11213,25)$, both word sizes yield ME generators despite only 459 nonzero terms in $\chi_d(x)$.

Discarding intermediate words costs $d$ recurrence steps per output. Nishimura \cite{Nishimura2024} uses power-of-two decimation at initialization, preserving the recurrence and cost per word. Efficient generation for large odd factors remains an issue.

\section{Statistical Tests}
We applied BigCrush (TestU01 1.2.3 \cite{LEcuyerSimard2007}; 106 tests, 160 statistics, about $2^{38}$ 32-bit numbers or $2^{43}$ bits) to all 43 32-bit ME sets in Table~\ref{tab:results}. For fixed $\chi$, $d$ and initial state, each 64-bit word gives two successive 32-bit outputs (upper half first). We did not test the 64-bit ME sets separately. We count distinct test numbers with $p$-values outside $[0.001,0.999]$ in the summary.

LinearComp (tests 80 and 81) was flagged in all 43 runs and MatrixRank (68--71) in 31. These tests detect linear dependencies not eliminated by ME; such failures need not preclude Monte Carlo use for long-range, high-order dependencies \cite{PannetonLEcuyerMatsumoto2006}. The three $p=31$ runs had 48--52 other flagged test numbers; BigCrush uses more than one period of outputs. For $p\geq61$, 31 of 40 runs had no other flags; Table~\ref{tab:bigcrush} lists the other nine. CollisionOver was flagged in five runs at distinct parameter settings. Outside LinearComp and MatrixRank, no test number was flagged in more than one of these 40 runs, supporting the generators' statistical quality.

\begin{table}[tb]
\caption{Flagged BigCrush tests other than LinearComp and MatrixRank for 32-bit ME generators with $p\geq61$.}
\label{tab:bigcrush}
\centering
\begin{tabular}{rrl}
\hline
$p$ & $d$ & Test no. (name)\\
\hline
107 & 31 & 23 (ClosePairs)\\
107 & 77 & 11 (CollisionOver)\\
521 & 131 & 19 (BirthdaySpacings)\\
607 & 75 & 7 (CollisionOver)\\
2281 & 323 & 9 (CollisionOver), 96 (HammingIndep)\\
4423 & 149 & 22 (ClosePairs)\\
19937 & 235 & 12 (CollisionOver)\\
23209 & 71 & 5 (CollisionOver)\\
86243-a & 197 & 74 (RandomWalk1)\\
\hline
\end{tabular}
\end{table}

\section{Conclusion}
We found 83 ME parameter sets, including Wu's seven and three more within his range. At both word sizes, the median defect fell sharply from $d=1$ to $d=11$, but individual profiles are not monotone. Only three polynomial--decimation factor pairs were ME at both word sizes for odd $d\leq99$; ME at one word size does not imply ME at the other. For 32-bit ME generators with $p\geq61$, no BigCrush test number outside LinearComp and MatrixRank was flagged more than once.

\section*{Acknowledgment}
This work was supported by JSPS KAKENHI Grant Numbers JP25K07132 and JP26K00620.

ChatGPT (OpenAI) assisted with manuscript preparation, literature searches, programming, and mathematical discussions. The authors take full responsibility for the paper.

\end{document}